%% file: main.tex
\documentclass[a4paper, reqno]{amsart}

\usepackage{marginnote}

\input{preamble}

\begin{document}

\nolinenumbers

\title{\afbf{Wilson conjecture for omega-categorical Lie algebras, the Kostrikin case}}

\author[C. d'Elb\'{e}e]{Christian d\textquoteright Elb\'ee $^\dagger$}
\address{University of the Basque Country, Department of Mathematics (Leioa) / Institute for Logic, Cognition, Language and Information (Donostia-San Sebastián), Basque Country, Spain}
\email{christian.delbee@ehu.eus}
\urladdr{\href{http://choum.net/\textasciitilde chris/page\textunderscore perso/}{http://choum.net/\textasciitilde chris/page\textunderscore perso/}}

\thanks{
$(\dagger)$ Supported by the Basque Government grant reference number IT1913-26 and the PID2025-171325NB-I00 grant funded by MICIU/AEI/10.13039/501100011033 and FEDER/EU. Also supported by the Ramon y Cajal grant RYC2023-042677-I funded by MICIU/AEI/10.13039/501100011033 and by ESF+.
}

\author[G. Traustason]{Gunnar Traustason}
\address{University of Bath, Department of Mathematical Sciences}
\email{g.traustason@bath.ac.uk}

\date{\today}

\maketitle

 \begin{center}
 \begin{minipage}{.8\textwidth}
 \section*{Abstract}
We prove that every $\omega$-categorical $n$-Engel Lie algebra of characteristic $p\geq n$ is nilpotent.
 \end{minipage}
 \end{center}

\section{Introduction}

A structure (group, Lie algebra, associative algebra) is \textit{$\omega$-categorical} if its first-order theory has a unique countable model. Equivalently, $M$ is $\omega$-categorical if for every $n\in \N$, the component-wise action of $\Aut(M)$ on the cartesian power $M^n$ has finitely many orbits. The reader unfamiliar with model theory may take the latter as a definition. Recall that a group (or a Lie algebra) is $n$-Engel if it satisfies the following identity (we use the left-normed convention for brackets: $[x,y,z] = [[x,y],z]$)
\[[x,\underbrace{y,\ldots, y}_{n\text{ times}}] = 1 \text{ (or $0$)}.\]
In a foundational paper \cite{wilson1981}, Wilson starts a systematic study of $\omega$-categorical groups and states a conjecture which is easily seen to be equivalent to the following statement (see \cite{delbee2024engel3}).

\begin{conjecture*}[Wilson, 1981]\label{conj:wilson}
    Every $\omega$-categorical $n$-Engel $p$-group is nilpotent.
\end{conjecture*}

The Wilson conjecture is the main open question in the theory of $\omega$-categorical groups. Wilson and Apps proved that, under the conjecture, $\omega$-categorical groups are essentially built off boolean powers of finite groups \cite{Apps83A,wilson1981}: they admit a finite characteristic series $G = G_1\triangleright \cdots \triangleright G_s = 1$ such that each successive quotient $G_i/G_{i+1}$ is either elementary abelian, or a boolean power of a finite simple group. In \cite{Apps83A}, Apps gives the formal arguments leading to this analysis of $\omega$-categorical groups via characteristic series. The author also makes the following comment \enquote{locally nilpotent $\aleph_0$-categorical Lie rings might serve as an interesting intermediate case}. The analogue of the Wilson conjecture for Lie algebras is the following statement, which we will refer to as the Wilson conjecture for Lie algebras, even though it was not explicitly stated by Wilson. 

\begin{conjecture*}
 Every $\omega$-categorical $n$-Engel Lie algebra is nilpotent.
\end{conjecture*}

The Wilson conjecture has been solved under extra model-theoretic assumptions but seems overall out of reach for now. A few general structural results were obtained in the 1980s by Rosenstein, Cherlin, Wilson, Apps \cite{Rosenstein1973, wilson1981, Apps83A,Apps83B, Apps83C} then later by Macpherson \cite{Macpherson1988ubiquitousomcatgroups} and Archer and Macpherson \cite{ArcherMacpherson1997}. 
Model theorists have been quite successful in analyzing the structure of \textit{tame} $\omega$-categorical groups, starting with Felgner \cite{Felgner1978} who described the stable ones, followed then by a series of results by Baur, Cherlin, Macintyre  \cite{BCM79}, Macpherson (e.g. Wilson's conjecture holds for NSOP groups \cite{Macpherson1988ubiquitousomcatgroups}), Krupinski, Wagner, Evans, Derakhshan, Dobrowolski \cite{DerakhshanWagner1997, EvansWagner2000, Krupinski2012, DobrowolskiWagner2020} (see \cite{DobrowolskiWagner2020} for a nice history section of the advances in this approach). Recently Macpherson and Tent \cite{macpherson2024omegacategoricalpseudofinitegroups} studied pseudofinite $\omega$-categorical groups, with refined conjectures in that case. 

The strategy introduced in \cite{delbee2024engel3} by the first-named author to attack the Wilson conjecture takes a different approach, parameterizing the problem through refined algebraic properties ($n$-Engel conditions) rather than extra model-theoretic assumptions. It mainly draws from a connection to local/global nilpotency questions revolving around problems of Burnside type. One readily sees the analogy between the Wilson conjecture and the $n$-Engel group problem \cite{Traustason2011EngelGroups}: \textit{every $n$-Engel group is locally nilpotent}, still open to this day. The extra $\omega$-categoricity assumption provides an expected stronger conclusion: from local nilpotency to global nilpotency. The Wilson conjecture for Lie algebras connects directly to the Kostrikin problem \cite[2.5]{kostrikinAroundBurnside}: \textit{Every $n$-Engel Lie algebra is locally nilpotent}; solved by Zelmanov in his solution to the restricted Burnside problem \cite{Zelmanov1990,Zelmanov1991}, for which he received the Fields Medal in 1994. But the connection runs deeper, in particular in what concerns the Lie algebra analogue of the conjecture. An important part of the notions and methods occurring in the classical literature related to the restricted Burnside problem, in the work of Magnus, Higman, Kostrikin, Zelmanov and other \cite{Magnus1950, Higman1956, kostrikinAroundBurnside, Zelmanov88,Zelmanov1990, Zelmanov1991}, find their way in the study of $\omega$-categorical Engel Lie algebras.

At a more general level, the general approach of transferring problems across categories, from groups to Lie algebras, (the so-called \textit{Lie methods in group theory} \cite{Zelmanov95Lieringmethods, VaughanLee2011LiemethodsEngelgroups}), from Lie algebras to associative algebras (via the enveloping algebra), is omnipresent in the work on the restricted Burnside problem (it was crucial in reducing the restricted Burnside problem to a Lie algebra problem) and turns out to be inspirational as well for the study of $\omega$-categorical groups and Lie algebras. 

\begin{center}
    \includegraphics[scale=.27]{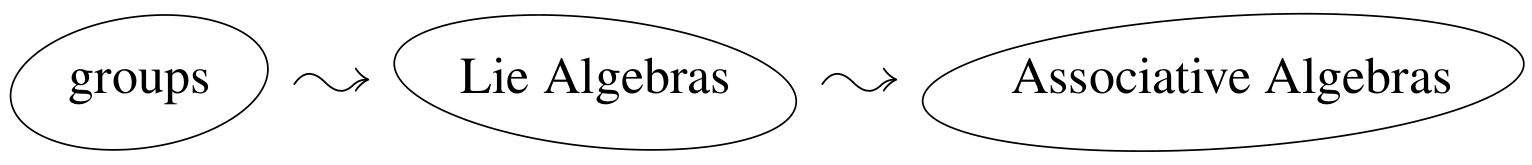}
\end{center}
At the rightmost side, our starting point is the following result of Cherlin yielding the analogue of the Wilson conjecture in the category of rings.

\begin{fact}\cite{cherlinnilringI,cherlinnilringII}\label{fact:cherlinI+II}
An $\omega$-categorical nilring is nilpotent. 
\end{fact}

Keeping on with the analogies above, the result of Cherlin is related to the Kurosh-Levitzki problem: \textit{every nilring of bounded nilexponent is locally nilpotent}, solved by Jacobson and Kaplansky \cite{Kaplansky1946, Jacobson1945}. At the general level, the arrows above are not sufficient to deduce a positive solution on the left from a positive solution on the right. This can be because the arrow does not transfer the notion of $\omega$-categoricity or because nilpotency does not transfer, see \cite[Section 2.2]{delbee2026liemethodscountablycategorical}. The arrows should rather be seen as a leverage for importing heuristics from one category to the other. That way, we also see the Lie algebra analogue of the Wilson conjecture as an intermediate case towards solving the Wilson conjecture itself. In fact, trans-categorial reductions may occur in particular cases. In \cite{delbee2026liemethodscountablycategorical}, the first-named author proves that $\omega$-categorical $4$-Engel groups of odd exponents are nilpotent, yielding an important unconditional result towards the Wilson conjecture, which transfers an earlier result on $3$-Engel Lie algebras of characteristic $5$ \cite{delbee2024engel3} via an exceptional case of the Lazard correspondence. Similarly, the methods that emerged in \cite{delbee4engelchar3} for solving the case of $4$-Engel characteristic $3$ relied on realizing the right arrow in a definable context. While only result for small values of the parameters $(n,p)$ were obtained until now, the machinery from \cite{delbee4engelchar3}  is pushed further in this paper to reach the \enquote{Kostrikin} case of the Wilson conjecture for Lie algebras.

\subsection{The Kostrikin case}
Kostrikin is mentioned here because of his important work on understanding $n$-Engel Lie algebras of characteristic $p>n$. He solved the restricted Burnside problem for groups of exponent $p$ in 1959 \cite{Kostrikin1959} by proving that $n$-Engel Lie algebras of characteristic $p>n$ are locally nilpotent. The connection was established earlier by Magnus \cite{Magnus1950}: the associated Lie ring of a group of exponent $p$ is $n$-Engel, for some $n<p$. In this paper, we prove that $\omega$-categorical $n$-Engel Lie algebras of characteristic $p\geq n$ are nilpotent, (Corollary \ref{cor:kostrikincaseofwilson}). It should be noted that the Wilson conjecture for Lie algebras is known to hold \textit{asymptotically} by a famous theorem of Zelmanov \cite{Zelmanov88}: for each $n\in \N$ there exists $N$ such that $n$-Engel Lie algebras of characteristic $p$ are nilpotent, for all $p>N$. The reduction from $p\gg n$ to $p>n$ is important since, even with $p>n$, $n$-Engel Lie algebras of characteristic $p$ may manifest rather nasty behaviour. In particular, our solution settles the important case of $4$-Engel Lie algebras of characteristic $5$, a notoriously hard case, directly connected to the general Burnside problem for groups of exponent $5$ (by the theorem of Magnus mentioned above) and which is still open to this day. It is quite surprising that the Wilson conjecture for $4$-Engel $5$-groups could be solved using Lie methods from the $3$-Engel characteristic $5$ Lie algebras, while the case of $4$-Engel Lie algebras of characteristic $5$ used a quite abstract approach. 

\subsection{Consequence for $\omega$-categorical groups} Our result also settles a general case of the Wilson conjecture. Given an $\omega$-categorical $p$-group $G$, it is easy to see that $G$ is uniformly locally nilpotent \cite[Fact 2.1]{delbee2024engel3}, by which we mean that the nilpotency class of $r$-generated subgroups is bounded only in terms of $r$. 
\begin{corollary*}[Corollary \ref{cor:consequencforgroup}]
Let $G$ be an $\omega$-categorical $p$-group in which the nilpotency class of $3$-generated subgroups is strictly less than $p$. Then $G$ is nilpotent.
\end{corollary*}
This result follows from an application of the Lazard correspondence and a fundamental result on $n$-Engel groups from Abdollahi and the second-named author \cite{AbdollahiTraustason2002}.

\subsection{Sketch of the proof of the main result}
Let $L$ be a Lie algebra, and let $A = A(L)$ be the associative subalgebra of the linear endomorphisms $\End(L)$ of $L$ generated by the set $\ad(L)$ of adjoint maps $x\mapsto [x,a]$. Then $\Aut(L)$ acts not only on $L$ but also on $A$. In \cite{delbee4engelchar3}, the first-named author proved that $\omega$-categorical $4$-Engel Lie algebras of characteristic $3$ are nilpotent using the following strategy. Using a few reductions, a commutating identity in $A(L)$ were isolated, namely that for all $x,y,z,t\in \ad(L)$
\[(x^3y^3)(z^3t^3) = (z^3t^3)(x^3y^3). \tag{$\star$}\]
This implies that $A$ admits an $\Aut(L)$-invariant commutative subalgebra $B\seq A$. It was then proved that the $\omega$-categoricity of $L$ transfers to the algebra $B_a$ of germs of $B$ at a given $a\in L$. By Cherlin's result (Fact \ref{fact:cherlinI+II}), this algebra $B_a$ is nilpotent. Further reductions show that in fact $B = 0$, and then that $x^3 = 0$ for all $x\in \ad(L)$. At that point, we have reduced the question to $3$-Engel Lie algebras of characteristic $3$, which are known to be nilpotent by a classical result of Higgins \cite{higginsEngel}.

A quite similar strategy is applied to the case at hand, namely $n$-Engel Lie algebras of characteristic $p>n$, although at a much larger scale. An important part of the machinery occurring in this paper were developed in \cite{delbee4engelchar3}, and notions such as Kostrikin's sandwiches, toasties (which are sandwiches of infinite thickness), $k$-strongness, etc, allows to do the necessary reductions (see \cite[Section 1.1, 1.2]{delbee4engelchar3} for more on those notions). The hardest step in the case at hand remains to isolate conditions under which the enveloping associative algebra $A$ admits a commutative and $\Aut(L)$-invariant subalgebra $B\seq A$. No general formula of the form $(\star)$ seemed to emerge. The existence of such $B$ follows here if one could prove, by way of contradiction, the existence of a nonvanishing \textit{central polynomial} for the associative algebra $A$, that is, a nonvanishing polynomial $f(x_1,\ldots,x_s)$ such that for all $a_1,\ldots, a_s\in A$ and $b\in A$, we have 
\[f(a_1,\ldots, a_s)b = bf(a_1,\ldots,a_s).\]
The algebra $B$ generated by the set of values of $f$ in $A$ provides the necessary commutative and $\Aut(L)$-invariant subalgebra, and similar reductions as above, using Cherlin's results, yields $B = 0$, a direct contradiction to the nonvanishing of $f$. To reach the existence of a central polynomial, we use the full strength of the theory of PI algebras. A classical theorem of Kemer \cite{Kemer1998} (or rather the positive characteristic version, proved by Belov \cite{Belov2003Commutant}, see Fact \ref{fact:kemer}) provides the existence of a non-vanishing central polynomial under two conditions on $A$:
\begin{enumerate}
    \item $A$ is verbally prime;
    \item $A$ satisfies a polynomial identity (PI).
\end{enumerate}
While the first condition is quickly seen to be fulfilled in our setting after a few reductions (see Lemma \ref{lm:Aisverballyprime}), the second condition is much deeper. Vaughan-Lee and Zelmanov \cite{VaughanLeeZelmanov1999} proved that this latter condition is satisfied for $k$-strong $n$-Engel Lie algebras of characteristic $p>n$, yielding the complete picture of the proof. We will come back on the phenomenon behind Vaughan-Lee and Zelmanov's result below. The theorem of Kemer also gives that $\omega$-categorical associative algebras have an $\Aut$-invariant commutative subalgebra (Theorem \ref{thm:omegacatalgecontaincommutative}).

An important remark concerning the general shape of the proof of our main result is that, unlike all the previous known cases of the Wilson conjecture for $n$-Engel Lie algebra \cite{delbee2024engel3,delbee4engelchar3}, the argument presented here is not based on an induction on $n$, but rather on a structural analysis of the enveloping algebra, based on the few general results available on $n$-Engel Lie algebras.

\subsection{Quantitative approach and $\ell$-number} The methods in this paper in fact prove a slightly better result than the one stated in the abstract. To understand how, let us zoom in at Cherlin's quantitative results on $\omega$-categorical nilrings. Recall that a structure $M$ is $\omega$-categorical whenever the action of $\Aut(M)$ on the cartesian power $M^n$ has finitely many orbits, for each $n\in \N$.

\begin{fact}\cite{cherlinnilringI}\label{fact:cherlinI}
If $A$ is a commutative nilring and the number of orbits in the action of $\Aut(A)$ on $A\times A\times A$ is finite, then $A$ is nilpotent. In particular,  an $\omega$-categorical commutative nilring is nilpotent. 
\end{fact}

\begin{fact}\cite{cherlinnilringII}
If $A$ is a nilring and the number of orbits in the action of $\Aut(A)$ on $A\times A\times A\times A\times A\times A$ is finite, then $A$ is nilpotent. In particular, an $\omega$-categorical nilring is nilpotent. 
\end{fact}

Given a class $\cC$ of locally nilpotent groups, Lie algebras or associative algebra, let us call its \textit{$\ell$-number} the smallest number $n$ (if it exists) such that for all $M\in \cC$, if the number of orbits in the action of $\Aut(M)$ on $M^n$ is finite, then $M$ is nilpotent. The result of Cherlin above gives $\ell\leq 6$ for nilrings and $\ell\leq 3$ in the commutative case. From \cite{delbee2024engel3} and \cite{delbee2026liemethodscountablycategorical}, we have that $\ell\leq 4$ for $3$-Engel groups of exponent $5$ and $3$-Engel Lie algebras of characteristic $5$. We obtain (Corollary \ref{cor:kostrikincaseofwilson}):
\begin{center}
    \textit{The $\ell$-number of $n$-Engel Lie algebras of characteristic $p>n$ is $\ell\leq 4$.}
\end{center}
This is obtained by an important refining of the approach taken in \cite{delbee2024engel3}, and a careful change of perspective on how to prove that $B_a$ above is $\omega$-categorical if $L$ is, see Section \ref{sec:interpretation}. Note that, even if the Wilson conjecture holds for groups or Lie algebras, it is not clear that the $\ell$ number should exist for $n$-Engel groups or Lie algebras. 


\subsection{Central polynomials in PI algebras} The core of our argument is the existence of a central polynomial in the enveloping algebra. The existence of central polynomials is a recurrent theme in PI algebras. It has roots in the following observation of Wagner in 1937 \cite{Wagner1937}: for matrices $A,B$ in the algebra $M_{2}$ of $2\times 2$ matrices (over any field), the trace of the commutator matrix $[A,B] = AB-BA$ is zero. By the Cayley-Hamilton theorem, the characteristic polynomial of $[A,B]$ is $x^2-\lambda Id$ hence $[A,B]^2$ is a diagonal matrix. This has two consequences: first, the polynomial $[x,y]^2$ is central in the algebra $M_2$, and further $M_2$ satisfies the polynomial identity $[[x,y]^2,z] = 0$. In 1956, Kaplansky \cite{Kaplansky1957} asks whether central polynomials exist for any matrix rings $M_n$ with $n\geq 2$. A positive answer was obtained independently by Formanek in 1972 \cite{Formanek1972} and by Razmyslov in 1973 \cite{Razmyslov1973}. Nonetheless, since the observation of Wagner, understanding the polynomial identities of matrix rings $M_n$ has been and is still today one of the most important challenges in the theory of PI algebras. In fact, $n = 2$ is the only case where a full description of the polynomial identities is available, see \cite{DrenskyFormanek2004} for an introduction to that topic.

In the case at hand, we work in the enveloping algebra $A$ of a Lie algebra $L$, which is far from resembling matrix algebras. Nonetheless, we could reduce to a case where $A$ shares one crucial property with $M_n$: \textit{verbal primeness} \cite{Amitsur1955}. The generalization of the result of Formanek and Razmyslov to verbally prime PI algebras given by Kemer and Belov \cite{Kemer1998, Belov2003Commutant} (Fact \ref{fact:kemer}) could then be applied, provided the enveloping algebra of $L$ satisfies a PI.

\subsection{When the enveloping algebra is PI} The question of when the enveloping algebra of a PI Lie algebra is itself a PI algebra is in itself an intriguing one. To our knowledge, this phenomenon was first observed by Zelmanov and connected to the following conjectures of his in \cite{Zelmanov95Lieringmethods}. Recall that a Lie algebra is \textit{$k$-strong} if the ideal generated by any element is nilpotent of class $<k$. 

\begin{conjecture*}[$(a)$ in \cite{Zelmanov95Lieringmethods}]
    Let $L$ be an $n$-Engel Lie algebra of characteristic $p>n$, then $L$ is $k$-strong for some $k$.
\end{conjecture*}

\begin{conjecture*}[$(c)$ in \cite{Zelmanov95Lieringmethods}]
    Let $L$ be an $n$-Engel Lie algebra of characteristic $p>n$, then the enveloping algebra $A(L)$ is PI. 
\end{conjecture*}

Those conjectures are directly connected with the asymptotic behaviour of the \textit{local nilpotency function}, which we explain now. When Zelmanov proved that $n$-Engel Lie algebras are locally nilpotent \cite{Zelmanov1990,Zelmanov1991}, he also established the existence of a function $f = f_{n,p}:\N \to \N$ such that every $r$-generated $n$-Engel Lie algebra over $\F_p$ is nilpotent of class $f(r)$. In order to estimate the growth rate of the functions $f_{n,p}$, the property of being a $k$-strong occurred in the work of Havas, Newman and Vaughan-Lee \cite{HavasNewmanVaughanlee1990}, Traustason \cite{TraustasonEngel3Engel41993} and again very recently by Vaughan-Lee \cite{vaughanlee20245engelliealgebrasii}. This is based on the following observation: a $k$-strong Lie algebra generated by $r$ elements is nilpotent of class at most $kr$. In other words, $k$-strong Lie algebras constitute a class of $n$-Engel Lie algebras for which the nilpotency function $f_{n,p}$ grows \textit{linearly}. If Conjecture $(a)$ holds, then $f_{n,p}$ grows linearly in the Kostrikin case. The fact that Conjecture $(a)$ implies Conjecture $(c)$ was stated by Zelmanov in \cite{Zelmanov95Lieringmethods} and later proved by Vaughan-Lee and Zelmanov in \cite{VaughanLeeZelmanov1999}. The content of the proof gives that the enveloping algebra of a $k$-strong $n$-Engel Lie algebra of characteristic $p>n$ is PI. The crucial step is that the Wilson conjecture for $n$-Engel Lie algebras of characteristic $p>n$ reduces to those Lie algebras which are $k$-strong (Lemma \ref{lm:omegacattoastieskstrong}).

The proof of Vaughan-Lee and Zelmanov is combinatorial, and stems from the very elegant proof by Latyshev \cite{Latyshev1972} of a classical theorem of Regev \cite{Regev1971,Regev1972}: the tensor product of two PI algebras is PI. In section \ref{sec:AisPI}, we draw from the ideas behind the proof of Vaughan-Lee and Zelmanov to obtain a general criterion for $k$-strong Lie algebra to have a PI enveloping algebra. This criterion (Corollary \ref{cor:ultimatePIcriterion}) is interesting on its own and could certainly be used in the future to prove that other classes of Lie algebras have a PI enveloping algebra.


This phenomenon could be investigated further in analogy with the sort of questions one asks when studying the relation between the associated Lie ring $L(G)$ of a given group $G$. For instance, the question of G. E. Wall in the Kourovka Notebook \cite[Problem 11.105(a)]{Kourovka1990} asks whether the associated Lie ring of a free group in a given variety is itself free in its variety. This question, answered negatively by Daniel Groves \cite{grovesdanielnonfreeassociatedliealgebra}, is still open today for free Burnside groups. Similar questions could be asked in the case of Lie algebras for which the enveloping algebra is PI: if the Lie algebra is free in its variety, is the enveloping algebra also free in its variety? Can one describe the identities of the enveloping algebra of e.g. $4$-Engel Lie algebras of characteristic $5$?

\subsection*{AI Statement}  Generative AI was not used to generate any of the mathematical ideas
presented here. It was used (by the first-named author) for literature exploration and bibliographical purposes.

\subsection*{Acknowledgement} The authors are very grateful to Gustavo Fern\'andez Alcober for inviting the second-named author to visit the Mathematics Department of the EHU during October-November 2026, when this work was produced.

\section{Preliminaries}

\subsection{Basic setting and notations} All Lie algebras and associative algebras here are over a field $\F$ of positive characteristic $p$. We use the left-normed bracket notation, defined inductively by $[a_1,\ldots,a_n] = [[a_1,\ldots,a_{n-1}],a_n]$. When $a_1 = a$ and $a_2 = \ldots = a_n = b$ we simply write $[a_1,\ldots ,a_n] = [a,b^{(n-1)}]$. For a Lie algebra $L$ over $\F$, we will denote by $\End(L)$ the (unital) algebra of linear endomorphisms of $L$. It is unital since it contains the identity map $\Id:x\mapsto x$. For $a\in L$, the adjoint map $\ad_a : x\mapsto [x,a]$ is linear, hence an element of $\End(L)$. The Jacobi identity gives that it is a derivation on $L$. 

Let $\ad:L\to \End(L)$ be the adjoint representation of $L$, which maps $a\in L$ to $\ad_a\in \End(L)$. Let $A(L)$ be the associative subalgebra of $\End(L)$ generated by the image $\ad(L)$. Here we consider the subalgebra in the category of non-necessarily unital rings, hence $A(L)$ is not necessarily unital, although it lives in the unital associative algebra $\End(L)$. The Jacobi identity gives that $\ad:L\to \ad(L)$ is a Lie algebra epimorphism with kernel $Z(L)$ the center of $L$. We also have that $\ad(L)$ is a Lie subalgebra of the Lie algebra $(A(L),+,[.,.])$ where the bracket is given by $[f,g] = fg-gf$ for all $f,g\in A(L)$. The associative algebra $A(L)$ is called the \textit{enveloping algebra of $L$}. An element of $\ad(L)$ is called a \textit{Lie element}.

As it is usual in this setting, we will adopt the right-sided notation $(a)f$ for the application of the function $f$ to an element $a$, in particular when $f$ is an endomorphism of $L$. We will most of the time identify an element $a$ of $L$ with its adjoint $\ad_a\in A(L)$. If $b,c\in L$ are seen as elements of $A(L)$, then the commutator $[b,c] = bc-cb$ (in the associative algebra sense) is the adjoint of the bracket $[b,c]\in L$, since by the Jacobi identity we have $[a,[b,c]] = [a,b,c] - [a,c,b]$. Therefore, we identify $[a,b,c]$ and $[a,c,b]$ with the elements $((a)\ad_b)\ad_c$ and $((a)\ad_c)\ad_b$ respectively.

The associative algebra of polynomials in countably many (noncommutative) variables $x_1,x_2,\ldots$ will be denoted $\F\vect{x}$ (the $x$ is symbolic here). We will sometimes rename variables by $y_i, z_j$. Every element $f$ of $A(L)$ is given by a polynomial expression $f = p(\ad_{b_1},\ldots, \ad_{b_k})$ where $p(x_1,\ldots, x_k)\in \F\vect{x}$ and $b_1,\ldots, b_k\in L$. We will mainly write $p(b_1,\ldots, b_k)$ for $p(\ad_{b_1},\ldots, \ad_{b_k})$. Assume for now that $p(x_1,\ldots, x_n)$ is a monomial $x_{i_1}\cdots x_{i_s}$. Then, for any $a\in L$ we adopt the notion 
\[
(a)f = [a,p(\ad_{b_1},\ldots, \ad_{b_k})] = [a, \ad_{b_{i_1}}\cdots \ad_{b_{i_s}}] = [a,b_{i_1},\cdots,b_{i_s}]
\]

This notation extends linearly to sums of monomials, hence for an arbitrary $f = p(\ad_{b_1},\ldots, \ad_{b_k})$ we will write:
\[(a)f = [a,p(b_1,\ldots, b_s)]\]
and often write $f = p(b_1,\ldots, b_s)$ with $b_i\in L$.

\subsection{Sandwiches and toasties} Following Kostrikin's terminology \cite{kostrikinAroundBurnside}, a \textit{sandwich} of a Lie algebra $L$ is an element $c$ satisfying the following two equalities
\[[a,c,c] = 0\text{ and }[a,c,b,c] = 0 \]
for all $a,b\in L$. In odd characteristic, the first equality implies the second. The \textit{thickness} of a sandwich $c$ is the smallest number $k$ such that 
\[[a,c,b_1,\ldots, b_{k+1},c]\neq 0\]
for some $a,b_1,\ldots,b_{k+1}$.
If there is no such $k$ the sandwich $c$ is \textit{of infinite thickness}. It is easy to see that $c$ is a sandwich of infinite thickness if and only if the principal ideal $I(c)$ is abelian. 

\begin{definition}
A Lie algebra generated (as a Lie algebra) by sandwiches is called a \textit{sandwich algebra}.
\end{definition}

It is easy to see that the set of sandwiches is closed under bracket and scalar multiplication (see \cite{kostrikinAroundBurnside, VaughanLee1993}), in particular, in a sandwich algebra, every element is a sum of sandwiches. 

For a given sandwich $c\in L$, we define the map $\sigma_c : x\mapsto x+[x,c]$. Then
\begin{align*}
    [\sigma_c(x),\sigma_c(y)] &= [x+[x,c],y+[y,c]] \\
    &= [x,y]+[x,[y,c]]+[x,c,y]+[x,c,[y,c]]\\
    &= [x,y]+[x,y,c]\\
    &= \sigma_c([x,y])
\end{align*}
Therefore, $\sigma_c$ is a Lie algebra endomorphism of $L$. Seeing $\sigma_c$ and an element of the unitary associative algebra $\End(L)$ of linear endomorphisms of $L$, we have $\sigma_c = \Id+\ad_c$. If $p$ is the characteristic of $\F$, it is also the characteristic of the associative algebra $\End(L)$, then 
\[\sigma_c^p = (\Id+\ad_c)^p = \Id + \ad_c^p = \Id\]
and therefore $\sigma_c$ is a Lie algebra automorphism of $L$, of order dividing $p$.

\begin{definition}
    A vector subspace $V$ of $L$ is \textit{$\Aut$-invariant} if $V^\sigma = V$ for all $\sigma\in \Aut(L)$.
\end{definition}

\begin{lemma}\label{lm:verbalvectorspacesareideals}
    Let $L$ be a sandwich Lie algebra over a field of positive characteristic. Then every $\Aut$-invariant vector subspace of $L$ is an ideal.
\end{lemma}
\begin{proof}
Let $c\in L$ be a sandwich and $a\in V$. As $\sigma_c$ is an automorphism of $L$, $\sigma_c(a)  = a+[a,c]\in V$ hence $[a,c]\in V$. Any element $b$ of $L$ can be written as a sum of sandwiches $b = c_1+\ldots+c_s$ hence $[a,b] = [a,c_1]+\cdots+[a,c_s]\in V$ and $V$ is an ideal of $L$.
\end{proof}

\begin{definition}
    An element of a Lie algebra that generates an abelian ideal is called a \textit{toastie}. A Lie algebra generated by toasties is called a \textit{toastie algebra}.
\end{definition}

The name toastie comes from \cite{delbee4engelchar3} and corresponds, in Kostrikin's terms to sandwiches of infinite thickness. Of course, a toastie algebra is a sandwich algebra. A systematic study of toastie algebras was initiated in \cite{delbee4engelchar3}. In a toastie algebra $L$ we denote by $S = S(L)$ the set of toasties of $L$. It is easy to check that $[c,a]\in S$ for all $c\in S$ and $a\in L$, therefore we have
\[L = \vect{S} = \Span(S).\]
In particular, in a toastie algebra, every element is a sum of toasties. It is immediate then that toastie algebras are locally nilpotent. Note that the sum of two toasties is not a toastie in general. When it comes to polynomial identities toastie algebras enjoy quite marvelous features (see also \cite{delbee4engelchar3}).
\begin{enumerate}
    \item A toastie algebra $L$ satisfies $[x,y^{(n)}] = 0$ if and only if $L$ satisfies $\sum_{\sigma\in \fS_n} x_{1\sigma}\cdots x_{n\sigma} = 0$.
    \item More generally, in a toastie algebra $L$, for any Lie polynomial $p(\vec x)$, there exists a multilinear Lie polynomial $m(\vec y)$ such that $L$ satisfies the identity $p(\vec x) = 0$ if and only if $L$ satisfies the identity $m(\vec y) = 0$. 
    \item If $L$ is a toastie algebra over a field $\F$ and $E$ is any field extension of $\F$. Then the extension of scalars $\Tilde{L} = L\otimes_\F E$ satisfies the same polynomial identities as $L$.
\end{enumerate}

\begin{lemma}\label{lm:omegacattoastiedef}
    Let $L$ be a Lie algebra where the number of orbits in the action of $\Aut(L)$ on $L$ is finite. Then there exists a number $s\in \N$ such that $c\in L$ is a toastie if and only if $c$ is a sandwich of thickness at least $s$.
\end{lemma}
\begin{proof}
The set of toasties can be written as
\[S = \set{x\mid \forall z\  [z,x,x] = 0}\cap \bigcap_{n\geq 1}\set{x\mid \forall y_1,\ldots,y_n,z\ [z,x,y_1,\ldots,y_n,x] = 0} \]
Each term of the intersection is a union of orbits in the action of $\Aut(L)$ on $L$. As there are only finitely many such orbits, there are only finitely many such terms which are distinct. Thus, there exists $s$ such that 
\[S = \set{x\mid \forall z\  [z,x,x] = 0}\cap \bigcap_{1\leq n\leq s}\set{x\mid \forall y_1,\ldots,y_n,z\ [z,x,y_1,\ldots,y_n,x] = 0} \]
\end{proof}

In the $\omega$-categorical context, toastie algebras are related to another notion which generalizes the $n$-Engel condition. Again, the name was given by the first-named author in \cite{delbee4engelchar3}, but the notion can be traced back much earlier.
\begin{definition}
    A Lie algebra $L$ is called \textit{$n$-strong} if any principal ideal is nilpotent of class at most $n-1$. 
\end{definition}
In other words, every Lie monomial where a single element occurs $n$-time vanishes. In particular, an $n$-strong Lie algebra is always $n$-Engel.

\begin{lemma}\label{lm:omegacattoastieskstrong}
    Let $L$ be a toastie algebra where the number of orbits in the action of $\Aut(L)$ on $L$ is finite. Then there exists $k\in \N$ such that every element is a sum of at most $k-1$ toasties. In particular, $L$ is $k$-strong.
\end{lemma}
\begin{proof}
The argument for the existence of $k$ is similar to the one of Lemma \ref{lm:omegacattoastiedef}, since $L$ can be written as the union, parametrized by $n$, of the $\Aut(L)$-invariant set of elements which are sums of $n$ many toasties. For the last part, take $a =c_1+\ldots+c_{k-1}$ where $c_i$'s are toasties. Then the product of $k$ elements of the ideal $I(a)$ generated by $a$ is a sum of monomials
\[
[\ldots, a,\ldots, a,\ldots, a\ldots]
\]
where $a$ occurs $k$ times. In each such monomial, developing $a = c_1+\ldots+ c_{k-1}$ give a sum of monomials 
\[
[\ldots, c_{i_1},\ldots, c_{i_j},\ldots, c_{i_k}\ldots].
\]
In each such monomial, one of the $c_{i_j}$ occurs at least twice and hence all of those monomials vanish.
\end{proof}

\subsection{PI for enveloping algebras of $k$-strong Lie algebras}\label{sec:AisPI} When specialized to associative algebras, the theory of varieties of structures leads to the beautiful theory of PI algebras. Recall that the associative algebra of polynomials in countably many variables is denoted by $\F\vect{x}$. An associative algebra $A$ is PI (\textit{polynomial identity}) if there exists a nonzero polynomial $p(\vec x)\in \F\vect{x}$ such that $p$ vanishes on $A$. In this section, we will extract from the proof of \cite[Proposition 1]{VaughanLeeZelmanov1999} a criterion for which $k$-strongness of $L$ implies that $A(L)$ is PI.

\begin{definition}
    Let $m\geq k\geq 1$. A permutation $\sigma\in \fS_m$ has a \textit{$k$-disorder} if there exists $1\leq j_1<\ldots<j_k\leq m$ such that $\sigma(j_1)>\sigma(j_2)>\ldots >\sigma(j_k)$.
\end{definition}

Given $m\geq k\geq 1$, the number permutations in $\fS_m$ without $k$-disorder is well-known and it is proved using Dilworth theorem \cite{Dilworth1950}. 

\begin{fact}\label{fact:numberofkdisorder}
    \cite[Lemma 8.1.3]{DrenskyFormanek2004}
    Given $m\geq k\geq 1$, the number of permutations in $\fS_m$ that do not have a $k$-disorder is at most $(k-1)^{2m}$.
\end{fact}

\begin{theorem}\label{thm:ultimatePI}
    Let $L$ be a $k$-strong Lie algebra and $A = A(L)$. Then, for each $r\in \N$ there exists $m\in \N$ and a nonzero multilinear polynomial 
    \[P_r(x_1,\ldots,x_m) = \sum_{\sigma\in \fS_m}\beta_\sigma x_{1\sigma}\cdots x_{m\sigma}\]
    such that for all $a_1,\ldots, a_m\in \ad(L)+\ldots+\ad(L)^r$ we have 
    \[P_r(a_1,\ldots,a_m) = 0.
    \]
\end{theorem}
\begin{proof}
We start with the following claim.
\begin{claim}\label{claim:Dnuniformilty}
Let $m\geq k\geq 1$ and let $D_{k,m}$ be the set of permutations in $\fS_m$ which do not have a $k$-disorder. Then for every $\sigma\in \fS_m$ there exists $\alpha_{\sigma,\tau}\in \F$ with $\tau\in D_{k,m}$ such that for every $b_1,\ldots, b_m\in L$ we have 
\[b_{1\sigma}\cdots b_{m\sigma} = \sum_{\tau\in D_{k,m}} \alpha_{\sigma,\tau} b_{1\tau}\cdots b_{m\tau}.\]
\end{claim}
\begin{proof}[Proof of the Claim]
The linearization of the $k$-strong condition yields that for all $u_0,\ldots, u_{k}\in A$ and $b_1,\ldots, b_k\in L$ we have
\[\sum_{\sigma\in \fS_k} u_0b_{1\sigma}u_1\ldots u_{k-1}b_{k\sigma}u_k = 0\]
(we also allow $u_i$ to not appear.) In particular, for $\sigma\in \fS_k$, we have:
\[u_0b_{1\sigma}u_1b_{2\sigma}\ldots \ldots u_{k-1}b_{k\sigma}u_k = - \sum_{\tau\in \fS_k\setminus \sigma} u_0b_{1\tau}u_1\ldots u_{k-1}b_{k\tau}u_k \tag{$\star$}\]

Consider the lexicographical ordering on permutations in $\fS_m$, by which we mean $\sigma<\tau$ if $(1\sigma,\ldots,m\sigma)$ is lexicographically earlier than $(1\tau,\ldots,m\tau)$. The coefficients $\alpha_{\sigma,\tau}$ will occur by induction. If $\sigma\in D_{k,m}$ then define $\alpha_{\sigma,\tau}$ to be $1$ if $\tau = \sigma$ and $0$ if $\tau\neq \sigma$. Then, assume that $u = b_{1\sigma}\cdots b_{m\sigma}$ and $\sigma$ has a $k$-disorder, that is, there are indices $1\leq j_1<\ldots<j_k\leq m$ such that $\sigma(j_1)>\sigma(j_2)>\ldots>\sigma(j_k)$. We may now use $(\star)$ to re-write 
\[u = b_{1\sigma}\ldots b_{(j_1)\sigma}\ldots b_{i\sigma}\ldots b_{(j_k)\sigma}\ldots b_{m\sigma}\]
as a sum of monomials whose permutations are lexicographically smaller than $\sigma$. As long as there is a $k$-disorder in one of those monomials, we may use $(\star)$ to re-write the monomial as a sum of smaller monomials. The process terminates as the ordering is well-founded, and $u$ can be written as a linear combination of monomials $b_{1\tau}\ldots b_{m\tau}$ with $\tau\in D_{k,m}$. 
By induction, the coefficient only depends on earlier induction step and ultimately depends on the initialisation, which depends only on $\sigma$.
\end{proof}

From Claim \ref{claim:Dnuniformilty} and Fact \ref{fact:numberofkdisorder}, we immediately get the following.
\begin{claim}\label{claim:dimensionofVm}
Let $m\geq k\geq 1$ and let $a_1,\ldots, a_m\in L$. Let $V_m = \Span(a_{1\sigma}\cdots a_{m\sigma}\mid \sigma\in \fS_m)$. Then the dimension of $V_m$ is at most $(k-1)^{2m}$.
\end{claim}

Let $r$ be given and $m$ be large enough so that \[m!> (\sum_{i = 1}^r (k-1)^{2i})^m.\]

Let $ l = (l_1,\ldots, l_m)\in \set{1,\ldots,r}^m$, $N_l = l_1+\ldots+l_m$ and let $b_1,\ldots, b_{N_l}\in L$. We define 
\begin{align*}
    c_1 &= b_1\cdots b_{l_1}\\
    c_2 &= b_{l_1+1}\cdots b_{l_1+l_2}\\
    &\vdots\\
    c_m &= b_{l_1+\ldots+l_{m-1}+1}\cdots b_{l_1+\ldots+l_m}
\end{align*}
Then for each $\sigma\in \fS_m$, the product $c_{1\sigma}\cdots c_{m\sigma}$ belongs to the vector space $V_{N_l} = \Span(b_{1\delta}\cdots b_{N_l\delta}\mid \delta\in \fS_{N_l})$, and by Claim \ref{claim:Dnuniformilty}, there exists $\alpha_{l,\sigma,\tau}$ for each $\tau\in D_{k,N_l}$ such that 
\[c_{1\sigma}\cdots c_{m\sigma} = \sum_{\tau\in D_{k,N_l}} \alpha_{l,\sigma,\tau} b_{1\tau}\cdots b_{(N_l)\tau}\]
Now, for each $\sigma\in \fS_m$, let $v_\sigma$ be the vector $(\alpha_{l,\sigma,\tau}\mid l\in \set{1,\ldots, r}^m, \tau\in D_{k,N_l})$. The length of the vector is given by the following, using Claim \ref{claim:dimensionofVm}:
\[\sum_{l\in \set{1,\ldots, r}^m} \abs{D_{k,N_l}}\leq \sum_{l_1 = 1,\ldots, l_m = 1}^r (k-1)^{2(l_1+\ldots+l_m)} = (\sum_{i = 1}^r(k-1)^{2i})^m
\]
As there are $m!$ such vectors, the choice of $m$ implies that there exists $\beta_\sigma\in \F$ for $\sigma\in \fS_m$ such that $\sum_{\sigma\in \fS_m} \beta_\sigma v_\sigma = 0$, i.e. $\sum_{\sigma\in \fS_m} \beta_\sigma\alpha_{l,\sigma,\tau} = 0$ for each $l\in \set{1,\ldots, r}^m$ and $\tau\in D_{k,N_l}$. Let \[P_r(x_1,\ldots,x_m) = \sum_{\sigma\in \fS_m} \beta_\sigma x_{1\sigma}\cdots x_{m\sigma}.\] Then, for any fixed $l\in \set{1,\ldots, r}^m$ and $c_i, b_i$ as above, we have 
\begin{align*}
    P_r(c_1,\ldots,c_m) &= \sum_{\sigma\in \fS_m} \beta_\sigma c_{1\sigma}\cdots c_{m\sigma}\\
    &= \sum_{\sigma\in \fS_m, \tau\in D_{k,N_l}} \beta_\sigma \alpha_{l,\sigma,\tau} b_{1\tau}\cdots b_{(N_l)\tau} \\
    &= \sum_{\tau\in D_{k,N_l}}(\sum_{\sigma\in \fS_m} \beta_\sigma \alpha_{l,\sigma,\tau})b_{1\tau}\cdots b_{(N_l)\tau}\\
    &=0
\end{align*}
Therefore, the multilinear polynomial $P_r(x_1,\ldots, x_m)$ satisfies $P_r(c_1,\ldots, c_m) = 0$ whenever $c_i$ are products of at most $r$ Lie elements in $A$. Let $a_1,\ldots, a_m$ be in $\ad(L)+\ldots+\ad(L)^r$, then each element is a sum of products length at most $r$ of Lie elements. As $P_r$ is multilinear, $P_r(a_1,\ldots,a_m)$ is a sum of terms $P_r(c_1,\ldots,c_m)$ where each $c_i$ is a products of length at most $r$ of Lie elements, which vanishes. It follows that $P_r(a_1,\ldots,a_m) = 0$.
\end{proof}

\begin{corollary}\label{cor:ultimatePIcriterion}
    Let $L$ be a $k$-strong Lie algebra such that there exists a nonzero polynomial $f(y_1,\ldots,y_s)\in \F\vect{x}$ and $r\in \N$ such that for all $a_1,\ldots,a_s\in A$, 
    \[f(a_1,\ldots,a_s)\in \ad(L)+\ldots+\ad(L)^r.\]
    Then $A$ is PI.
\end{corollary}
\begin{proof}
By Theorem \ref{thm:ultimatePI}, there exists $m$ and a polynomial $P_r(x_1,\ldots, x_m)$ which vanishes on elements of $\ad(L)+\ldots+\ad(L)^r$. Therefore, for $n = sm$, the polynomial \[Q(y_1,\ldots,y_n) = P_r(f(y_1,\ldots,y_s),\ldots,f(y_{(m-1)s+1},\ldots,y_{sm}))
\]
vanishes on all of $A(L)$.
\end{proof}

\begin{corollary}[Vaughan-Lee, Zelmanov \cite{VaughanLeeZelmanov1999}]\label{cor:VLZel}
Let $L$ be a $k$-strong $n$-Engel Lie algebra of characteristic $p>n$, then $A(L)$ is PI.
\end{corollary}
\begin{proof}
It is a classical results (see e.g. \cite[Proposition 4.6]{kostrikinAroundBurnside}) that for all $a_1,\ldots,a_{n}\in L$, the product $a_1\cdots a_n$ is a sum of monomials of the form $u_1\cdots u_s$ with $s<n$, so we may directly  apply Theorem \ref{thm:ultimatePI} since $A(L) = \ad(L)+\ldots +\ad(L)^{p-2}$.
For completeness, let us remind the core of the argument of the latter fact. As $\cdots a_{i+1}a_i\cdots  = \cdots a_{i}a_{i+1}\cdots+ \cdots [a_{i}a_{i+1}]\cdots$, every product $a_{1\sigma}\cdots a_{n\sigma}$ can be written as $a_1\cdots a_n+u$ where $u$ is a sum of monomials of the form $u_1\cdots u_s$ with $s<n$. From $\sum_{\sigma\in \fS_n} a_{1\sigma}\cdots a_{n\sigma} = 0$, we have that $n!a_1\cdots a_n$ is a sum of monomials of the form $u_1\cdots u_s$ with $s<n$. 
\end{proof}

The previous proof uses that $\ad(L)^{p-1}\seq \ad(L)+\ldots+\ad(L)^{p-2}$. This phenomenon is quite specific to the case of $n$-Engel Lie algebras with $p>n$. This can fail for $3$-Engel characteristic $2$, as showed by the following example.

\begin{example}
    Let $n\in \N$. We construct a Lie algebra $L(n)$ over $\F_2$ with two type of basis elements:
\begin{align*}
    &a_1,\ldots,a_n, \\
    &A_I,\text{one for each } I\subseteq\{1,\ldots,n\}
        \text{ (including the empty set)}
\end{align*}
We define a product on these as follows: $a_i a_j=0$ for all $1\leq i\leq j\leq n$ and $A_I  A_J=0$ for all
$I,J\subseteq\set{1,\ldots,n}$. Then
\[
  A_Ia_j=
  \left\{
    \begin{array}{cc}
      A_{I\cup\{j\}} & \text{if } j\not\in I\\
      0              & \text{otherwise}
    \end{array}
  \right.
\]
It is easy to see that this gives us a Lie algebra. The only case that
needs checking is for the triple $A_I,a_j,a_k$ where $j\neq k$
and $j,k\notin I$. Then we have
\[
  A_Ia_ja_k+a_ja_kA_I+a_kA_Ia_j=2A_{I\cup\{j,k\}}=0.
\]
It is easy to check that $L(n)$ is $3$-Engel and metabelian, i.e. satisfies the identity $[[x,y],[z,t]] = 0$. This implies that $A(L)$ also satisfies $[[x,y],[z,t]]=0$. Nonetheless, for $n\geq 3$, we have
  \[
    A(L)=\ad(L)+\cdots+\ad(L)^n
  \]
and $\ad(L)^n$ is not contained in $\ad(L)+\cdots+\ad(L)^{n-1}$. Indeed, for $m<n$ $A_{\emptyset}$ is mapped
by elements in $\ad(L)^m$ to a linear combination
of elements of the type $A_I$ where $\abs{I} = m<n$.
The element $\ad(a_1)\cdots\ad(a_n)$ however maps
$A_{\emptyset}$ to $A_{\{1,2,\ldots,n\}}$.
Therefore $\ad(a_1)\cdots\ad(a_n)$ is not in
$\ad(L)+\cdots+\ad(L)^{n-1}$.
\end{example}

\begin{definition}
(Zelmanov \cite{ZelmanovNilrings1992})
An element $a$ of an associative algebra $A$ will be called a \textit{second order element} of $A$ if $a^2=0$ and $axa=0$ for all $x\in A$.
\end{definition}

Those elements are classically used to solve the Kurosh-Levitzki problem in the finite nilexponent case. The notion of second order element and toasties relates as follows.

\begin{lemma}\label{lm:toastieimpliessecondorderelement}
    Let $L$ be a toastie algebra, then $A(L)$ is generated by second-order elements.
\end{lemma}
\begin{proof}
Since every element of $A(L)$ is a sum of product of elements of $L$, and every element of $L$ is a sum of toasties, it suffices to prove that a monomial $c_1\cdots c_k\in A(L)$ is a second order element as soon as $c_1,\ldots, c_k$ are toasties of $L$. Let $d = c_1\cdots c_k$ and $u\in A(L)$. As $u$ is a sum of monomials $a_1\cdots a_s$ with $a_i\in L$, $dud$ is a sum of terms of the form 
\[da_1\cdots a_s d = c_1\cdots c_k a_1\cdots a_s c_1\cdots c_k \]
which vanishes since $c_1$ is a toastie.
\end{proof}

We can get a more precise description of the polynomial identity when the Lie algebra is toastie, using the following well-known fact of Kemer, proving a conjecture of Volichenko.

\begin{fact}(Kemer, \cite{Kemer1993StandardIdentity})\label{fact:kemerstandardidentity}
Any PI algebra of positive characteristic satisfies the identity $\sum_{\sigma\in \fS_n} x_{1\sigma}\cdots x_{n\sigma} = 0$.
\end{fact}

\begin{lemma}\label{lm:Aisnil}
    If $L$ be a toastie algebra of positive characteristic such  $A(L)$ is PI. Then $A(L)$ is nil of bounded nilexponent, i.e. satisfies an identity of the form $x^n = 0$.
\end{lemma}
\begin{proof}
 Applying Fact \ref{fact:kemerstandardidentity}, there is $n$ such that $A(L)$ satisfies the identity $\sum_{\sigma\in \fS_n} x_{1\sigma}\cdots x_{n\sigma} = 0$. By Lemma \ref{lm:toastieimpliessecondorderelement}, $A(L)$ is generated by second-order elements. In particular, every element $a\in A(L)$ is a sum of second-order elements $a = c_1+\ldots+c_s$. Then
    \[a^n = \sum_{1\leq i(1)<\ldots<i(n)\leq s}(\sum_{\sigma\in \fS_n} c_{i(1\sigma)}\cdots c_{i(n\sigma)} ) = 0\]
\end{proof}


\subsection{Germs of commutative subalgebras of the enveloping algebra}\label{sec:interpretation}

Let $L$ be a Lie algebra with $A = A(L)$ the enveloping algebra. Let $\ad:L\to A$ be the adjoint representation. We first observe that $\Aut(L)$ acts on $A$ in the following way: every element $a$ of $A$ is of the form $a = p(\vec c)$ for some $\vec c\in \ad(L)$ and we define $a^\sigma = p(\vec c^\sigma)$. If the Lie algebra is centerless, then each $\sigma$ acts on $A$ as an automorphism of $A$, however this action of $\Aut(L)$ on $A$ is a priori not oligomorphic.

Let $B$ be an $\Aut(L)$-invariant associative subalgebra of $A$ and $a\in L$ such that for all $f,g\in B$, we have 
\[(a)fg = (a)gf.\]
Define $f\sim g$ if and only if $(a)f = (a)g$, and let $B_a$ be defined as $B/\sim$. Then $B_a$ is a well-defined commutative associative algebra. In \cite[Theorem 3.1]{delbee4engelchar3} was proved that, if $B$ is the algebra generated by the values of a given family of polynomials, then $B_a$ is interpretable (thus $\omega$-categorical) in $L$ as soon as $L$ is $\omega$-categorical. 

In this section, we revisit this construction and prove that we may define $B_a$ directly as a subset of $L$. One of the advantages of this approach is that it allows to conclude on the $\ell$-number of $n$-Engel Lie algebras of characteristic $p>n$.

\begin{theorem}\label{thm:interpretationofBa}
 Let $L$ be a Lie algebra for which the action of $\Aut(L)$ on $L\times L\times L\times L$ has finitely many orbits. Let $A = A(L)$ and $B\seq A$ be an $\Aut(L)$-invariant commutative associative subalgebra. Let $a\in L$ and $Ann(a) = \set{f\in B\mid (a)f = 0}$. Then the action of $\Aut(B/Ann(a))$ on $B/Ann(a)\times B/Ann(a)\times B/Ann(a)$ has finitely many orbits.
\end{theorem}

\begin{proof}
Let $\iota_a: B\to L$ be the natural evaluation map, given by $\iota_a(f) = (a)f$. Let 
\[B_a = \set{(a)f\mid f\in B}\seq L\]
be the image of $B$ by $\iota_a$. Then $\iota_a$ induces an isomorphism of associative algebras $\iota_a: B/Ann(a)\cong B_a$, where 
\[(a)f + (a)g = (a)(f+g)\text{ and } ((a)f)\cdot((a)g) = (a)(fg) .\]
The multiplication is well-defined as $B$ is commutative. Let $\Aut_a(L)\seq \Aut(L)$ be the stabilizer of $a$, i.e. the subgroup consisting of $\sigma\in \Aut(L)$ such that $a^\sigma = a$. Every $\sigma\in \Aut_a(L)$ acts on $B_a$ via the same action it has on $L$: if $u = (a)f$, with $f = q(\vec b)\in B$, then 
\[u^\sigma = ((a)f)^\sigma = ([a, q(\vec b)])^\sigma = [a^\sigma, (q(\vec b))^\sigma] = [a,q(\vec b^\sigma)] = (a)f^{\sigma}\]
This means that any automorphism $\sigma\in \Aut_a(L)$ restricts to an automorphism of $\Aut(B_a)$, and that an orbit in the action of $\Aut(B_a)$ on $B_a$ is a union of orbits in the action of $\Aut_a(L)$ on $B_a$. Similarly an orbit in the action of $\Aut(B_a)$ on $B_a\times B_a\times B_a$ is a union of orbits in the action of $\Aut_a(L)$ on $B_a\times B_a\times B_a$. 

It remains to show that the number of orbits in the action of $\Aut_a(L)$ on $B_a\times B_a\times B_a$ is finite. Given two triples $(u,v,w), (u',v',w') \in B_a\times B_a\times B_a$, we have that $(u,v,w)$ and $(u',v',w')$ are conjugated by an element of $\Aut_a(L)$ if and only if $(a,u,v,w)$ and $(a,u',v',w')$ are conjugated by an element of $\Aut(L)$, therefore, the number of orbits in the action of $\Aut_a(L)$ on $B_a\times B_a\times B_a$ is bounded by the number of orbits in the action of $\Aut(L)$ on $L\times L\times L \times L$, which is finite.
\end{proof}

\begin{remark}
    The commutativity of $B$ is crucial here, in order to form the associative algebra $B/Ann(a)$. Of course, the previous theorem readily generalizes to any cartesian power, replacing $(B/Ann(a))^3$ by $(B/Ann(a))^k$ and $L^4$ by $L^{k+1}$.
\end{remark}

\section{Proof of the main result}

In a given algebra $A$ over $\F$, a \textit{central polynomial} is a polynomial $p(x_1,\ldots, x_s)\in \F\vect{x}$ such that for all $a_1,\ldots,a_s,b\in A$ we have 
\[p(a_1,\ldots,a_s)b = bp(a_1,\ldots,a_s).\]

\begin{definition}
    An associative algebra $A$ is \textit{verbally prime} if for all $p(\vec x), q(\vec y)\in \F\vect{x}$ with disjoint sets of variables ($\vec x\cap \vec y = \emptyset$), if $p(\vec x)q(\vec y) = 0$ is an identity of $A$, then $p(\vec x) = 0$ or $q(\vec y)=0$ is an identity of $A$.
\end{definition}

The crucial ingredient of the proof is the following result originally proved by Aleksandr Kemer \cite{Kemer1998} for characteristic $0$ and then by Belov \cite{Belov2003Commutant} for arbitrary characteristic.

\begin{fact}\label{fact:kemer}
(Kemer, Belov)
    Any nonzero verbally prime PI algebra admits a nonvanishing central polynomial.
\end{fact}

We make two useful observations. Given a Lie algebra $L$, let $A = A(L)$. Let $p(x_1,\ldots,x_k)\in \F\vect{x}$ be an associative polynomial and let 
\[
\mathcal Q := \set{p(r_1(\vec x^1),\ldots, r_k(\vec x^k))\mid r_1,\ldots, r_k\in \F\vect{x}}\seq \F\vect{x}
\]
Namely, $\mathcal Q$ is the image of $\F\vect x$ through the evaluation map of the polynomial $p$.
Then, we have 
\[\Span([a,p(\vec b)]\mid \vec b\in A) = \Span([a,q(\vec c)]\mid a\in L,\vec c\in L, q\in \mathcal Q).\]
Therefore, it is clear that $\Span([a,p(\vec b)]\mid \vec b\in A)$ is $\Aut(L)$-invariant. Now assuming further that $L$ is centerless, we have 
\[\Span([a,p(\vec b)]\mid \vec b\in A) = 0\text{ if and only if $p(\vec x) = 0$ is an identity of $A$}.\]

\begin{lemma}\label{lm:Aisverballyprime}
    Let $L$ be a characteristically simple toastie algebra, then $A(L)$ is verbally prime.
\end{lemma}
\begin{proof}
Let us assume that $L$ is nonabelian, therefore $L$ is perfect and centerless. Let $p(\vec x), q(\vec y)$ be as in the hypotheses, i.e. such that $p(\vec x)q(\vec y) = 0$ is an identity of $A(L)$. Let $I = \Span([a,p(\vec b)]\mid a\in L,\vec b\in A)$. By the preceding remark, $I$ is an $\Aut(L)$-invariant vector space, hence by Lemma \ref{lm:verbalvectorspacesareideals} it is an ideal. As $L$ does not have nontrivial $\Aut(L)$-invariant ideals, either $I = 0$ in which case $p(\vec x) = 0$ is an identity of $A(L)$ since $L$ is centerless, or $I = L$. In that second case, observe that 
\[0 = \Span([a,p(\vec b)q(\vec c)]\mid a\in L,\vec b,\vec c\in A)=\Span([[a,p(\vec b)],q(\vec c)]\mid a\in L,\vec b,\vec c\in A) = \Span([a,q(\vec c)]\mid a\in L,\vec c\in A).\]
As $L$ is centerless, $q(\vec y) = 0$ is an identity of $A(L)$.
\end{proof}

\begin{theorem}\label{thm:mainPIomegacatnilpo}
    Let $L$ be a characteristically simple toastie algebra in which the action of $\Aut(L)$ on $L\times L\times L\times L$ has finitely many orbits. If $A(L)$ satisfies a PI, then $L$ is abelian.
\end{theorem}
\begin{proof}
    Assume that $L$ is nonabelian, so that $A := A(L)$ is not null. We will reach to a contradiction. By Lemma \ref{lm:Aisverballyprime}, $A$ is both PI and verbally prime, so by Fact \ref{fact:kemer}, $A$ admits a nonvanishing central polynomial $p(x_1,\ldots,x_s)\in \F\langle x\rangle$. As $p$ is nonvanishing, there exists $c_1,\ldots, c_s\in A$ such that $p(c_1,\ldots, c_s)$ is a nonzero element of $A$, which by definition yields the existence of an element $d_0\in L$ such that 
    \[[d_0,p(c_1,\ldots, c_s)]\neq 0\]
    As $A$ is generated by $\ad(L)$, there exists a tuple $d_1,\ldots, d_t\in \ad(L)$ such that for each $1\leq i\leq s$ we have $c_i = f_i(d_1,\ldots,d_t)$ for some $f_i\in \F\langle x\rangle$. Let 
    \[q(y_1,\ldots,y_t) = p(f_1(y_1,\ldots,y_t),\ldots, f_s(y_1,\ldots, y_t))
    \]
    The associative polynomial $q(y_1,\ldots,y_t)$ satisfies the following:
    \begin{itemize}
        \item $q(y_1,\ldots,y_t)$ is nonvanishing on $\ad(L)$: since $q(d_1,\ldots, d_t) = p(c_1,\ldots,c_s)\neq 0$;
        \item $q(b_1,\ldots,b_t)$ is central in $A$, for all $b_1,\ldots,b_t\in \ad(L)$: since $q(b_1,\ldots, b_t)$ is an instance of $p$ and $p$ is central in $A$.
    \end{itemize}
Let $B$ be the associative subalgebra of $A$ generated by the set of all values $q(\vec b)$ for $\vec b\in A$. By the above, $B$ is a commutative subalgebra of $A$. It is $\Aut(L)$-invariant, hence by hypotheses and Theorem \ref{thm:interpretationofBa}, for any $a\in L$ the action of $\Aut(B/Ann(a))$ on the cartesian cube
\[B/Ann(a)\times B/Ann(a)\times B/Ann(a)\]
has finitely many orbits. Further, as $L$ is uniformly locally nilpotent, $A(L)$ is nil (it is even of bounded nilexponent by Lemma \ref{lm:Aisnil}). By Cherlin's theorem (Fact \ref{fact:cherlinI}), $B_a$ is nilpotent. It follows that there is some $k = k(a)$ such that for all $\vec b_1,\ldots, \vec b_k\in L$, we have 
\[[a,q(\vec b_1),\ldots, q(\vec b_k) ]= 0.\tag{$\star$}\]
Further, finiteness of the action of $\Aut(L)$ on $L$ yields that there is a uniform such $k\in \N$, not depending on $a$. Consider the verbal vector spaces for $1\leq i\leq k$:
\[
S_i := \Span([a,q(\vec b_1), \ldots ,q(\vec b_i)]\mid a,\vec b_1,\ldots,\vec b_i\in L)  
\]
By Lemma \ref{lm:verbalvectorspacesareideals}, each $S_i$ is an ideal of $L$. Further, $S_1\neq \set{0}$ since  $[d_0,q(d_1,\ldots,d_t)]\neq 0$. As $L$ does not have nontrivial $\Aut$-invariant ideals, we have $S_1 = L$. Observe now that 
\[S_2 = \Span([a,q(\vec b)]\mid a\in S_1,\vec b\in L)\]
and therefore, $S_2 = S_1 = L$. An immediate iteration yields that $S_i = L$ for all $1\leq i\leq k$. In particular, we have $S_k = L$, which contradicts $(\star)$.
\end{proof}

\begin{corollary}\label{cor:kostrikincaseofwilson}
    Let $L$ be an $n$-Engel Lie algebra of characteristic $p>n$. If the action of $\Aut(L)$ on $L\times L\times L\times L$ has finitely many orbits, then $L$ is nilpotent.
\end{corollary}
\begin{proof}
The reduction to characteristically simple Lie algebras proceeds as in \cite[Corollary 3.7] {delbee4engelchar3}. As $L$ has only finitely many $\Aut(L)$-invariant subsets, it has a maximal chain: 
\[L = I_1\rteq \ldots \rteq I_s = 0\]
of $\Aut(L)$-invariant ideals where $I_{i+1}$ is an ideal of $I_i$. Now each successive quotient $I_i/I_{i+1}$ is characteristically simple, and still $n$-Engel of characteristic $p>n$. Further, the action of $\Aut(I_i/I_{i+1})$ on the fourth cartesian power also have finitely many orbits. By Higgins Theorem \cite{higginsEngel}, it is enough to prove that each quotient is nilpotent. We therefore assume that $L$ is characteristically simple, $n$-Engel of characteristic $p>n$ and that the action of $\Aut(L)$ on $L\times L\times L\times L$ has finitely many orbits.

By Kostrikin's Theorem \cite{kostrikinAroundBurnside}, $L$ has a nontrivial toastie, and therefore is generated by toasties, so $L$ is a toastie algebra. By Lemma \ref{lm:omegacattoastieskstrong}, $L$ is $k$-strong for some $k$ and by Corollary \ref{cor:VLZel}, $A(L)$ is PI. We conclude using Theorem \ref{thm:mainPIomegacatnilpo}.
\end{proof}

\begin{corollary}
    Let $L$ be an $\omega$-categorical $p$-Engel Lie algebra of characteristic $p$ then $L$ is nilpotent.
\end{corollary}
\begin{proof}
In any $p$-Engel Lie algebra of characteristic $p$, the element $[a,b^{(p-1)}]$ is central in $L$, for any $a,b\in L$, hence $L/Z(L)$ is $(p-1)$-Engel by Corollary \ref{cor:kostrikincaseofwilson}.
\end{proof}

\begin{corollary}\label{cor:consequencforgroup}
    Let $G$ be an $\omega$-categorical $p$-group in which the nilpotency class of $3$-generated subgroups is strictly less than $p$. Then $G$ is nilpotent.
\end{corollary}
\begin{proof}
First, $G$ is $n$-Engel for some $n<p$ and locally finite by \cite[Fact 2.1]{delbee2024engel3}. By \cite{AbdollahiTraustason2002}, $G^p$ is nilpotent hence we may assume that $G$ has exponent $p$. We invoke the (local) Lazard correspondence (see e.g. \cite[Section 3.2.]{delbee2026liemethodscountablycategorical}), so that $G$ is the domain of a definable Lie algebra $L$ over $\F_p$ in which every $3$-generated subalgebras are nilpotent of class $<p$. Then $L$ is $\omega$-categorical and is $n$-Engel for $n<p$, so nilpotent by Corollary \ref{cor:kostrikincaseofwilson}. Therefore $G$ is also nilpotent.
\end{proof}

The strategy of our proof also gives the following.
\begin{theorem}\label{thm:omegacatalgecontaincommutative}
    Let $A$ be any nonzero $\omega$-categorical associative algebra. Then $A$ has a nonzero $\Aut(A)$-invariant commutative subalgebra.
\end{theorem}
\begin{proof}
It is classical (see e.g. \cite{MacintyreRosenstein1976}) that $A$ is PI, since 
\[\bigcup_{n\in \N} \set{a\in A\mid \exists b\in A\ a = b^n}\]
is a finite union by $\omega$-categoricity. Also, $A$ admits only finitely many $\Aut(A)$-invariant subalgebras and let us take a minimal nonzero one $B$. Then $B$ admits no proper $\Aut(B)$-invariant subalgebra. 
If $B^2 = 0$ we are done, so assume not. Then $B$ is verbally prime. Indeed, assume that $f(\vec x)g(\vec y) = 0$. Define $C$ to be the algebra generated by the valued of $f(\vec x)$ and $D$ the one generated by the values of $g(\vec x)$. Both $C$ and $D$ are $\Aut(B)$ invariant and $CD = 0$ by assumption. If both are nonzero, then $C = D = B$ and hence $CD = B^2 = 0$, contradicting $B^2 \neq 0$. Therefore, one of $C$ or $D$ is zero hence $f(\vec x)= 0$ or $g(\vec x) = 0$ identically on $B$. We conclude that $B$ is verbally prime hence by Fact \ref{fact:kemer}, the center of $B$ is nonzero. As the center of $B$ is $\Aut(B)$-invariant, $B$ is commutative.
\end{proof}
\begin{remark}
Note that the previous theorem gives a new proof of the noncommutative version of the result of Cherlin (Fact \ref{fact:cherlinI+II}) directly from the commutative case. Assuming that $\omega$-categorical nilalgebra might not be nilpotent, there is a counterexample $B$ minimizing the number of $\Aut$-orbits. By \cite[Lemma 2]{cherlinnilringII} $B$ does not have proper $\Aut(B)$-invariant nonzero subalgebra. By Theorem \ref{thm:omegacatalgecontaincommutative}, $B$ is commutative, hence nilpotent by the commutative case of Cherlin (Fact \ref{fact:cherlinI+II}), a contradiction. The passage from algebra to rings works as in \cite[Section 1.7]{delbee2026liemethodscountablycategorical}.
\end{remark}

\bibliographystyle{plain}
\bibliography{biblio.bib}{}

\end{document}

%% file: preamble.tex
\usepackage{anysize}

\usepackage{lineno}
\linenumbers

\usepackage[T1]{fontenc}
\usepackage[style=french]{csquotes}

\usepackage{amssymb,latexsym}
\usepackage{amsmath,amsthm}
\usepackage{amsfonts,mathrsfs}
\usepackage{mathtools}

\usepackage{stmaryrd}

\usepackage{mathptmx} 

\usepackage{halloweenmath}

\usepackage{multicol}

\usepackage{tikz-cd}

\usepackage{todonotes}

\usepackage[dvipsnames]{xcolor}

\usepackage[all]{xy}
\usepackage{graphicx}

\usepackage{xcolor,url}
\usepackage{hyperref}
\hypersetup{
    colorlinks,
    citecolor=blue,
    filecolor=blue,
    linkcolor=black,
    urlcolor=blue
}

\usepackage{enumitem}

\usepackage{ytableau}

\usepackage{listings}
\usepackage{color}

\definecolor{dkgreen}{rgb}{0,0.6,0}
\definecolor{gray}{rgb}{0.5,0.5,0.5}
\definecolor{mauve}{rgb}{0.58,0,0.82}

\usepackage{forest}

\usepackage{tabularray}
\UseTblrLibrary{diagbox}

\usepackage{etoolbox}
\patchcmd{\section}{\normalfont}{\normalfont\color{airforceblue}}{}{}
\patchcmd{\subsection}{\normalfont}{\normalfont\color{airforceblue}}{}{}

\theoremstyle{plain}
\newtheorem{theorem}{Theorem}[section]

\newtheorem{corollary}[theorem]{Corollary}
\newtheorem{lemma}[theorem]{Lemma}

\newtheorem{fact}[theorem]{Fact}

\newtheorem*{theorem*}{Theorem}
\newtheorem*{corollary*}{Corollary}
\newtheorem*{conjecture*}{Conjecture}

\theoremstyle{definition}
\newtheorem{definition}[theorem]{Definition}
\newtheorem{example}[theorem]{Example}

\theoremstyle{remark}
\newtheorem{remark}[theorem]{Remark}
\newtheorem{claim}{Claim}

\newcommand\N{\mathbb{N}}

\newcommand\F{\mathbb{F}}

\def\cC{\mathcal{C}}

\newcommand\fS{\mathfrak{S}}

\newcommand{\End}{\mathrm{End}}

\newcommand{\Id}{\mathrm{Id}}

\def\seq{\subseteq}

\def\rteq{\trianglerighteq}

\newcommand{\set}[1]{\{ {#1} \}}
\newcommand{\vect}[1]{\langle {#1} \rangle}
\newcommand{\abs}[1]{\lvert {#1} \rvert}

\DeclareMathOperator{\Aut}{Aut}

\DeclareMathOperator{\ad}{ad}
\DeclareMathOperator{\Span}{Span}

\definecolor{airforceblue}{rgb}{0.36, 0.54, 0.66}

\newcommand{\afbf}[1]{\textcolor{airforceblue}{\textbf{#1}}}

\def\Ind{\setbox0=\hbox{$x$}\kern\wd0\hbox to 0pt{\hss$\mid$\hss}
\lower.9\ht0\hbox to 0pt{\hss$\smile$\hss}\kern\wd0}
\def\Notind{\setbox0=\hbox{$x$}\kern\wd0\hbox to 0pt{\mathchardef
\nn=12854\hss$\nn$\kern1.4\wd0\hss}\hbox to
0pt{\hss$\mid$\hss}\lower.9\ht0 \hbox to 0pt{\hss$\smile$\hss}\kern\wd0}

\def\indi#1{\mathop{\ \ \hbox to 0ex{\hss$\vert^{\hbox to 0ex{$\scriptstyle#1$\hss}}$\hss}
\lower1ex\hbox to 0ex{\hss$\smile$\hss}\ \ }}

\def\nindi#1{\mathop{\ \ \hbox to 0ex{\hss$\!\not{\vert}^{\hbox to 0ex{$\scriptstyle\,#1$\hss}}$\hss}
\lower1ex\hbox to 0ex{\hss$\smile$\hss}\ \ }}
